%% file: p_sequentialanalysis.tex
\documentclass[]{interact}

\usepackage[algo2e,ruled]{algorithm2e}
\usepackage{bbm}
\usepackage[colorlinks,citecolor=blue,urlcolor=blue,unicode]{hyperref}
\usepackage[dvipsnames,svgnames,x11names]{xcolor}

\usepackage{epstopdf}%
\usepackage{subfigure}%

\usepackage{natbib}%
\bibpunct[, ]{(}{)}{;}{a}{}{,}%
\renewcommand\bibfont{\fontsize{10}{12}\selectfont}%

\theoremstyle{plain}%
\newtheorem{theorem}{Theorem}[section]
\newtheorem{lemma}[theorem]{Lemma}
\newtheorem{corollary}[theorem]{Corollary}
\newtheorem{proposition}[theorem]{Proposition}

\newtheorem{assumption}{H\hspace{-3pt}}

\theoremstyle{definition}

\newtheorem{example}[theorem]{Example}

\theoremstyle{remark}
\newtheorem{remark}{Remark}

\newcommand{\rev}[1]{#1}
\newenvironment{mainrevision}{}{}
\providecommand{\cH}{\mathcal H}

\newcommand{\one}{\mathbbm{1}}

\newcommand{\PP}{{\mathbb P}}

\newcommand{\EE}{\mathbb{E}}

\newcommand{\wt}{\widetilde}

\newcommand{\mc}[1]{\mathcal{#1}} %

\def\E{\mathbb{E}}

\def\PP{\mathbb{P}} %
\newcommand{\CPP}[3][]
{\ifthenelse{\equal{#1}{}}{{\mathbb P}\left(\left. #2 \, \right| #3 \right)}{{\mathbb P}_{#1}\left(\left. #2 \, \right | #3 \right)}}
\newcommand{\CPE}[3][]
{\ifthenelse{\equal{#1}{}}{{\mathbb E}\left[\left. #2 \, \right| #3 \right]}{{\mathbb E}_{#1}\left[\left. #2 \, \right | #3 \right]}}

\usepackage{bm}%

\def\1{\mathbbm{1}}

\newcommand{\remCRD}[1]{}
\newcommand{\modCRD}[1]{#1} %

\newcommand{\bnu}{\ensuremath{{\bm \nu}}}

\newcommand{\X}{\ensuremath{{\mathcal X}}}
\newcommand{\mP}{\ensuremath{{\mathbb P}}}
\newcommand{\mE}{\ensuremath{{\mathbb E}}}
\newcommand{\cF}{\ensuremath{{\mathcal F}}}

\newcommand{\cC}{\ensuremath{{\mathcal C}}}

\newcommand{\cT}{\ensuremath{{\mathcal T}}}

\newcommand{\onesub}[1]{\mathbbm{1}_{\{#1\}}} %

\begin{document}


\title{Active sampling for change-point detection}

\author{
\name{Charles R.\ Doss\textsuperscript{a}\thanks{CONTACT Charles R.\ Doss. Email: cdoss@umn.edu} and Qiuyun Zhu\textsuperscript{b}}
\affil{\textsuperscript{a}School of Statistics, University of Minnesota, Minneapolis, MN, USA; \textsuperscript{b}Department of Statistics and Actuarial Science, University of Iowa, Iowa City, IA, USA}
}

\maketitle

\begin{abstract}
  \input{./include-tex/abstract.tex}

\end{abstract}


\begin{amscode}
62L10; 62L05; 62L15; 62C10
\end{amscode}

\input{./include-tex/main.tex}

\section*{Disclosure statement}

We have no conflicts of interest to declare.

\smallskip

\noindent {\bf AI Disclosure}: The manuscript was developed largely between 2023 and early 2026. Claude Opus 5 was used for proofreading the manuscript. Generative AI was not used for any coding or simulation studies.

\section*{Funding}

The first author gratefully acknowledges partial support by NSF grant DMS-2210312.

\bibliographystyle{tfcad}
\bibliography{ref.bib}

\appendix

\input{./include-tex/appendix.tex}

\end{document}

%% file: include-tex/abstract.tex
In many multi-stream surveillance or quickest changepoint detection
scenarios, there are sampling constraints. In this paper we study procedures
for active sampling when only some out of many streams can be sampled at
each time point and the goal is to detect the first stream or streams that
change. We present a Thompson sampling algorithm based on independent
Shiryaev statistics from each data stream\modCRD{, based on independent Geometric$(p)$ priors on the change times.} Unlike other algorithms this
produces an interpretable ranking of streams.
\modCRD{We provide a bound on the expected number of observations from each
unchanged stream. We also establish a Bayesian false-alarm bound.  }
\modCRD{Under our conditions, which include known pre- and post-change
distributions,}
the conditional average detection delay is at most $\log A/(I-\log(1-p))+O(1)$ as $A\to\infty$
where $I$ is the post-change Kullback--Leibler information.
\modCRD{Interestingly, we show that the same bound holds for a greedy rule (which selects deterministically), yielding the perhaps surprising finding that
  Thompson sampling exploration
   may not be important in this
active sampling scenario. }

%% file: include-tex/main.tex
\section{Introduction}

This paper is about bandit procedures for active sampling control when the goal is to detect %
online changes in some out of many data streams which cannot all be observed at once. 
High-dimensional streaming data is commonplace nowadays, and in many cases there are constraints or limitations on the sampling or observation process. 
In many modern applications---including sensor networks, cyber-intrusion monitoring, industrial process control, and epidemiological surveillance---one cannot continuously observe all data streams, but must instead select a subset of components to sample at each time step. In many cases in practice, simple (deterministic) rules are used to determine sampling, without regard to any statistical properties of the system involved.
Even if deterministic rules are sometimes preferred for simplicity or fairness for surveillance during long `in control' periods, it can be helpful to have a ranking of which data streams would ideally be best to sample during periods of heightened risk when policy makers are concerned about a change occurring. In some such cases extra resources can be used so that the deterministic rule can be modified, or constraints relaxed to allow extra sampling of the most important streams. Thus, understanding active sampling procedures for change-point detection is important.

This work builds upon two well-developed literatures. The first is the quickest change-point detection literature, where the goal is to design stopping rules that minimize detection delay subject to false-alarm constraints. We cannot fully survey the very extensive literature, but classical procedures include CUSUM-type methods based on generalized likelihood ratios
\citep{lordenProceduresReactingChange1971, laiSequentialChangepointDetection1995, bassevilleDetectionAbruptChanges1993}
and Shiryaev's Bayesian procedure and the related Shiryaev–Roberts and Pollak procedures
\citep{shiryaevOptimumMethodsQuickest1963,robertsComparisonControlChart1966,pollakOptimalDetectionChange1985,Tartakovsky_Nikiforov_Basseville_2019}.
Yet most existing theory assumes all components are fully observed at each time, limiting its applicability under sampling constraints.
The second relevant body of work is the multi-armed bandit literature, where the focus is on adaptive sampling policies that balance exploration of uncertain arms with exploitation of those believed to yield higher rewards. Foundational contributions include the Lai–Robbins asymptotic efficiency criterion
\citep{laiAsymptoticallyEfficientAdaptive1985}  and regret analyses of stochastic bandits
\citep{pmlr-v31-agrawal13a,bubeckRegretAnalysisStochastic2012}.
However, while regret bounds are central in the MAB setting, controlling metrics related to `detection delay' is the goal  in sequential analysis.

Recently,
\cite{liuAdaptiveSamplingStrategy2015, xian2018nonparametric, 10.1109/tit.2021.3074961, zhang2022bandit}
have combined these two lines of work by studying procedures for change detection under sampling control.
\cite{liuAdaptiveSamplingStrategy2015}
propose a ``top-r adaptive sampling'' algorithm which is normality-based;
\cite{xian2018nonparametric} consider a nonparametric  %
CUSUM-based approach based on anti-ranks. These two methods are justified by simulation studies only.
\cite{10.1109/tit.2021.3074961} focus on a ``myopic'' sampling scheme,
which cycles through each stream in turn and continues sampling a stream and computing a CUSUM statistic until the CUSUM returns to $0$ (or triggers a change detection), and then moves on to sample the next stream. 
They show their procedure is second-order optimal for Lorden's optimality criterion. 
Although their algorithm can easily be extended to sampling more than 1 stream at a time, their theoretical results would no longer apply and it is not at all clear how to extend them.
Another concern is that it would be ideal if a procedure could provide some type of ranking or information about which streams would be the most informative to sample. Unfortunately the myopic procedure does not provide such information, it is just an algorithm to follow; it seems best suited for automated surveillance systems, but less well suited when humans are in the loop. 

\cite{zhang2022bandit} develop a procedure they describe as Thompson Sampling (although their procedure is not based on a proper Bayesian prior) based on the Shiryaev-Roberts(-Pollak) method for change-point detection. They show positive performance of their `TSSRP' procedure via simulation and some theoretical results, but regret guarantees and average detection delay bounds are still lacking for this or any Bayesian-type procedure. 

Scenarios of  surveillance, monitoring, or quality control with sampling constraints arise in many ways.
\cite{xian2018nonparametric} discuss examples such as the military setting of unmanned vehicle surveillance when there are more spaces to explore than vehicles, the environmental monitoring setting with many electronic sensors that must preserve their battery life over extended lifetimes, and the setting of monitoring of streaming images when data volume and computational power constrains the ability to fully examine each image frame in real time.

Here, we are partially motivated by infectious disease surveillance systems,
such as wastewater monitoring for COVID-19
\citep{osbornWastewaterSurveillanceSARSCoV22024,
  dossWastewaterMeasuresSARSCoV22025, ouyangDynamicLinearModels2025}.  In
such systems, wastewater from wastewater treatment plants (WWTPs) is analyzed
in a lab in order to assess the quantity of viral genetic material in the
water and thus in the population the WWTP serves. This can serve as an early
warning detection system for disease outbreak.  In large scale monitoring
systems, it is generally the case that due to lab and transportation
constraints it is impossible to ship and process wastewater samples for every
WWTP every day in the system. In infectious disease surveillance, there are
periods of heightened risk (for instance because of known outbreaks outside
of the current system). In such periods policy makers may have extra
resources and would like to know which data streams (WWTPs) would be most
advantageous to sample from.

{Our goal in this paper is to bound the regret for adaptive sampling algorithms for change-point detection. We first  }
present a new Thompson sampling Shiryaev-type Bayesian procedure for adaptive sampling control based on independent geometric priors for the local change time in each data stream.
The geometric prior connects to the literature on Shiryaev change-point procedures,
and is both computationally scalable and theoretically tractable. 
The procedure also outputs an actual ranking of the streams at each time point $t$ which is more interpretable (and thus more flexible and usable in scenarios like public health surveillance systems where an algorithmic rule may not always be followed verbatim) than a  `myopic' algorithm.
\modCRD{Our main contribution is then a theoretical analysis of the Shiryaev procedure and the greedy procedure.
  (Note that by letting the geometric prior parameter $p$ go to $0$, we get a deterministic, greedy version of the (normally randomized) procedure of \cite{zhang2022bandit}, i.e.\ a version of
  \cite{zhang2022bandit} with no randomization; but these Shiryaev-Roberts procedures are not immediately covered by our results.)
  We work in the setting where the pre- and post-change distributions are known, which is a common starting point for changepoint procedures
  (e.g., as in \cite{zhang2022bandit}). We do the analysis under the assumption that the stream laws are homogeneous, although this could be relaxed. 
  We then bound the expected number of observations from each unchanged stream under Algorithm~\ref{alg:thompson}.}
\modCRD{  %
  Then under our assumptions Corollary~\ref{cor:cadd} bounds the conditional average detection delay by $\log A/(I+o)+O(1)$ as $A\to\infty$, where $I$ is the post-change Kullback--Leibler information and $o=-\log(1-p)$.
  Interestingly, our bounds apply to the non-random (greedy) procedure, in addition to the Shiryaev procedure, which is perhaps a surprising finding.
}
Our methodology provides decision makers (whether human or automated) with a tool for surveillance and data monitoring in complex, resource-constrained environments. 

\section{Problem Formulation}\label{sec:model}
\rev{Let $\X$ be the observation space and $[K]=\{1,\ldots,K\}$ the set of streams.} Let $X_{k,t} \in \X$ denote the observation from stream \rev{$k\in[K]$} at time $t=1,2,\ldots$. We use the convention that $\nu_k$ is the final pre-change time for stream $k$. \rev{Let $\lambda$ be a common dominating measure for the pre- and post-change laws on $\X$, and let $f_k^0$ and $f_k^1$ denote their respective densities for stream $k$ with respect to $\lambda$. Conditional on the change-point vector $\bnu=(\nu_1,\ldots,\nu_K)$, observations are independent across streams and over time. The density of $X_{k,t}$ is $f_k^0$ when $t\le\nu_k$ and $f_k^1$ when $t>\nu_k$.} Thus, $X_{k,\nu_k+1}$ is the first post-change observation. In particular, $\nu_k=0$ means that $X_{k,1}$ is post-change, while $\nu_k=\infty$ denotes an unchanged stream.
We let $\nu^{(1)}:=\min_k\nu_k$ denote the earliest final pre-change time, so the first distributional change becomes effective at time $\nu^{(1)}+1$. We seek to detect this first change. \rev{Throughout, for every stream $k$, the pre- and post-change laws are mutually absolutely continuous and their densities $f_k^0$ and $f_k^1$ differ on a set of positive $\lambda$-measure.} \rev{For each stream $k$ and state $i=0,1$, the parameter $\theta_k^i$ specifying the density $f_k^i$ is known.} This assumption is common in sequential change-point detection (see, e.g., \cite{Tartakovsky_Nikiforov_Basseville_2019}); it yields useful methodology and can be relaxed in future research.

If all the data can be observed, this problem can be solved by applying sequential change point detection on each stream. The problem becomes harder  since  we can only select a subset of all streams to observe at each time $t$.
Suppose that at time $t$, we can only observe $n$ samples and we let the indicator function $\delta_{k, t} \in \{0,1\}$ be $1$ if (and only if) we have observed the sample for $k$-th stream at time $t$. In that case, $\sum_{k = 1}^K \delta_{k, t} = n \le K$, for all $t =1,2,\ldots$. We denote the subset of streams we select to observe by $Z_t := \{k: \delta_{k, t} =1\}$. Then at time $t$, based on previous observations, we need select which stream to observe and use some stopping criterion $\cT$ to raise an alarm, representing that we have detected the change-point at some stream. The ultimate objective is to find a best policy to choose $Z_t$ and the optimal stopping time $\cT$ to minimize the average  delay to detection (ADD) from the first change point, which is defined as 
\begin{align*}
  ADD(\cT) = \mE \left(\cT - \nu^{(1)} | \cT > \nu^{(1)}\right).
\end{align*}
\rev{Under this convention, detection upon observing the first post-change observation has delay one.}

\section{Our Approach}
In this section, we will first review the Bayesian approach for single stream change-point detection on finding the optimal stopping time. We extend this idea to the case where there is unobserved data and formulate a new stopping time $\cT$. Then we hope to develop a policy to choose $Z_t$ to minimize the loss function $ADD(\cT)$ for this specific $\cT$. We use a Thompson sampling algorithm to solve this problem.

\subsection{Background on the Shiryaev Procedure}
\label{sec:backgr-shiry-proc}
The Bayesian approach to single-stream change-point detection dates back to \cite{shiryaevOptimumMethodsQuickest1963}. \rev{In this single-stream discussion we fix a stream $k$ and write its observations as $X_t$.} Consider the following model, using the same convention as above: conditional on $\nu$, the observations $X_1,\ldots,X_\nu$ have pre-change density ${f_k^0}$, and $X_{\nu+1},X_{\nu+2},\ldots$ have post-change density ${f_k^1}$. Thus, $\nu$ is the final pre-change time and $X_{\nu+1}$ is the first post-change observation. We let $\mP_t$ and $\mE_t$ denote the probability measure and expectation when $\nu=t$. In the Bayesian approach, $\nu$ is a random variable with a prior distribution. \rev{Throughout the paper we use the geometric prior with probability $p$. Thus}
\[
  {\mP(\nu=t)=p(1-p)^t,\qquad t=0,1,\ldots,\quad 0<p<1.}
\]
Let $\cF=(\cF_t)_{t=0}^\infty$ be the filtration generated by $X_1,X_2,\ldots$, with $\cF_0=\{\emptyset,\X^\infty\}$ and $\cF_t=\sigma(X_1,\ldots,X_t)$ for all $t=1,2,\ldots$. Because an alarm at time $t$ is raised after observing $X_t$, it is a false alarm precisely when $t\le\nu$, before the first post-change observation $X_{\nu+1}$ has been seen. Accordingly, \rev{for a target false-alarm probability $0<\alpha<1$,} define
\[
  \cC_\alpha(\cF)
  =\{\cT:\cT\text{ is a stopping time with respect to }\cF,
       \ \mP(\cT\le\nu)\le\alpha\}.
\]
We seek a stopping time $\cT\in\cC_\alpha(\cF)$ that minimizes $ADD(\cT)=\mE(\cT-\nu\mid\cT>\nu)$ for $\alpha\in(0,1)$. Shiryaev proved that the optimal procedure compares $\mP(\nu<t\mid\cF_t)$, the posterior probability that at least one post-change observation has been seen by time $t$, with a detection threshold. We express the procedure as follows. Define the statistic $R_{t,p}$ by
\begin{equation}\label{eq:R}
  R_{0,p} = {0}, \quad R_{t,p} = (1 + R_{t-1,p})  \frac{L_t}{1-p}, \quad t\ge1,
\end{equation}
where $L_t = {{f_k^1}(X_t)}/{{f_k^0}(X_t)}$
is the likelihood ratio for the $t$-th observation. One can then check that
$\mP(\nu<t\mid\cF_t)=R_{t,p}/(R_{t,p}+1/p)$.
\rev{For fixed $p$ and an alarm threshold $A>0$,} the Shiryaev procedure is based on the stopping time
\[  {\cT_S(A)} = \inf \{ t\ge 1: R_{t,p} \ge A \}.
\]
If $A=A_\alpha$ is chosen so that the \rev{probability of false alarm (PFA)} of ${\cT_S(A)}$ equals $\alpha$, then ${\cT_S(A)}$ minimizes $\mE(\cT-\nu\mid\cT>\nu)$ subject to $\mP(\cT\le\nu)\le\alpha$, for $0<\alpha<{1}$.
When $p \to 0$, the Shiryaev detection statistic in (\ref{eq:R}) converges to the  Shiryaev–Roberts (SR) detection statistic with update
\begin{equation}
  R_{0,0} = 0, \quad R_{t,0} = (1 + R_{t-1,0}) L_t, \quad \text{for all }  t = 1, 2, \ldots.
\end{equation}

\subsection{Stopping Time for Multiple Streams with Unobserved Data}\label{sec:multiple:streams:setup}
Here we mimic the approach for a single stream to obtain a multi-stream statistic $R_{k,t}$ and corresponding stopping time. This new statistic can recover the single-stream statistic \rev{$R_{t,p}$} when all the data are observed.
Since we assume that all the streams are independent, we place independent prior distributions on $\nu_k$, $k = 1, \ldots, K$, such that
\rev{each $\nu_k$ follows the same geometric distribution,}
\begin{equation}\label{eq:prior}
  {\mP(\nu_k=t)=p(1-p)^t,\qquad t=0,1,\ldots,\quad 0<p<1.}
\end{equation}
\rev{At time $t$ we observe $Y_t=(X_{k,t}:k\in Z_t)$, indexed by the selected streams. Write $\cF_t=\sigma(Z_s,Y_s:1\le s\le t)$ for the observed history and take $\cF_0$ to be the trivial $\sigma$-field. Define the likelihood ratio $\widetilde L_{k,t}=f_k^1(X_{k,t})/f_k^0(X_{k,t})$ for each stream and time.}
The statistic $R_{k,t} \equiv R_{k,t,p}$ for the $k$-th stream is constructed as follows.  Let
\begin{equation}\label{eq:R_k}
  R_{k,0} = {0},
  \quad R_{k,t} = (1 + R_{k, t-1})  \frac{L_{k,t}}{1-p},\quad \text{for all }
  t = 1, 2, \ldots,
\end{equation}
where
\begin{equation*}
  L_{k,t} = \begin{cases}
    {\wt L_{k,t}}, &\delta_{k, t} = 1,\\
  1 , &\delta_{k, t} =0.
\end{cases}   
\end{equation*}
The statistic $R_{k,t}$ follows an update similar to (\ref{eq:R}), except that when the $k$-th stream is not observed at time $t$, i.e., $\delta_{k,t}=0$, we set its likelihood ratio $L_{k,t}$ to $1$ because no information is obtained. The following proposition describes this statistic.

\begin{proposition}\label{prop:nu:posterior}
  \rev{Under the geometric prior in \eqref{eq:prior}, we have}
  \begin{equation}
    \label{eq:1}
    \mP(\nu_k < t|\cF_t)  = \frac{R_{k,t}}{R_{k,t}+ 1/p}
    \quad    \text{ and } \quad
    \mP(\nu_k \le t|\cF_t)  = \frac{R_{k,t}+1}{R_{k,t}+ 1/p}.
  \end{equation}
\end{proposition}

\rev{Here, $\mP(\nu_k<t\mid\cF_t)$ is the posterior probability that $X_{k,t}$ is post-change (equivalently, that the change has already become effective by time $t$), whereas $\mP(\nu_k\le t\mid\cF_t)$ is the posterior probability that $X_{k,t+1}$ will be post-change.}
\begin{mainrevision}
Before choosing streams at time $t$, the posterior probability that $X_{k,t}$ is post-change is
\[
 \pi_{k,t}:=\mP(\nu_k\le t-1\mid\cF_{t-1})
 =\frac{R_{k,t-1}+1}{R_{k,t-1}+1/p},\qquad k\in[K],\quad t\ge1.
\]
\end{mainrevision}
In this paper, we focus on local identification, meaning that we would like to detect the first change point and identify the stream(s) that changed.  
{\rev{After observing the data at time $t$, the updated probabilities
  $\pi_{k,t+1}=\mP(\nu_k\le t\mid\cF_t)$ give a preliminary ranking of the streams.}
  Proposition~\ref{prop:nu:posterior} gives the formula for computing these probabilities and shows that their ranking is the same as that of the $R_{k,t}$. \rev{We use this fact in the algorithm below.}}
Thus the stopping time can be defined by
\begin{equation}\label{eq:T}
	{\cT(A)} =  \inf\{t\ge1: R_t \ge A \},
\end{equation}
where $R_t = \max_k R_{k,t}$.

\begin{remark}
	For simplicity, we use i.i.d.\ prior distributions for the change points of all streams. \rev{The procedure can also be implemented with stream-specific prior parameters, but for simplicity our theoretical guarantees below assume a single shared $p$.} If the pre- and post-change distributions differ across streams,
	we can also place different thresholds for different streams, by letting  $\cT(A) =  \inf\{t\ge1: R_{k,t} \ge A_k, \text{ for some } k \}$, but again for simplicity of notation we present results for  a single $A$ value.
\end{remark}

\subsection{Bayesian Thompson sampling Shiryaev detection algorithm}
Given the stopping time $\cT\equiv\cT(A)$ from the previous section and the same prior on $\bnu$, our goal is to find the best policy for selecting streams to minimize $ADD(\cT)=\mE(\cT-\nu^{(1)}\mid\cT>\nu^{(1)})$. This is a multi-armed bandit problem. Because the stopping time is constructed in a Bayesian setting, we use Thompson sampling, a randomized Bayesian algorithm, for stream selection.

{At time $t$, if a change has already occurred, then the loss is simply
  \begin{equation}
    \label{eq:7}
    l_t=   \onesub{\cT>t}  =\onesub{\sup_{i\le t} R_i < A}.    
  \end{equation}
  On the other hand, if at time $t$ a change has not occurred, then all actions incur no loss.
  We may thus consider minimizing any loss we choose without affecting performance.  %
  Thus we may take \eqref{eq:7} as our loss for all times $t$.
  We note that  traditional bandit problems usually assume that the loss function at time $t$ only depends on the observations at time $t$, but here  $l_t$ depends on all histories.  However, given that we are still running the algorithm at time $t$ and so have not stopped at time $t-1$, the time $t$ loss depends only on $R_t$.
  Thompson sampling first samples from the posterior conditional on the history and {then selects the arm(s) with the top draws.} We use the same idea here. At time $t$, we first sample $\bm\nu(t)$ from its posterior distribution given \rev{the observed history $\cF_{t-1}$}, and then select the $n$ arms (where $n$ is the sampling budget) with the smallest expected losses given $\bm\nu(t)$ and $\cF_{t-1}$. We denote the expected loss from selecting stream $k$ at time $t$, conditional on $\bm\nu(t)$ and $\cF_{t-1}$, by $\mu_k(t)$. If there is a stream $i$ such that $(1+R_{i,t-1})/(1-p)\ge A$, selecting any other stream $k\ne i$ still yields $R_t\ge R_{i,t}\ge A$, so $\mu_k(t)=0$. Otherwise, we calculate $\mu_k(t)$ as follows. \rev{In the single-stream comparison below, $Z_t=k$ means that $Z_t=\{k\}$, so the observation is $X_{k,t}$.}
\rev{For each stream $k$, define
\[
 F_k^{(i)}(x):=\mP_{X\sim f_k^i}\!\left\{
 \frac{f_k^1(X)}{f_k^0(X)}<x\right\},
 \qquad i=0,1,\quad x>0.
\]
Let $\widetilde I_k(t)=\one_{\{\nu_k(t)\le t-1\}}$ be the sampled state.}
\begin{align}\label{eq:cond:exp:loss}
  \mu_k(t;\cF_{t-1}, \bm\nu(t)) &:= \mE(l_t | \cF_{t-1}, Z_t = k,\onesub{\nu_k \le t-1}\rev{=\widetilde I_k(t)} ) \nonumber \\
  & = \mP\left((1 + R_{k,t-1})\frac{L_{k,t}}{1-p} < A | R_{k,t-1},\onesub{\nu_k \le t-1}\rev{=\widetilde I_k(t)} \right) 
     \nonumber \\
  &\rev{=F_k^{(\widetilde I_k(t))}\!\left(\frac{A(1-p)}{1+R_{k,t-1}}\right).}
\end{align}
\rev{When the stopping criterion $R_t\ge A$ is met, the algorithm stops and the loss remains $0$ thereafter. The check in Algorithm~\ref{alg:thompson} is applied after all statistics are updated at time $t$. In particular, if $(1+R_{i,t-1})/(1-p)\ge A$ for some stream $i$, then $R_{i,t}\ge A$ even when $i$ is not selected, and the global check stops the procedure at time $t$. Sampling the full vector $\bm\nu$ from its posterior can be costly. Because $\mu_k(t)$ depends on $\nu_k$ only through $\onesub{\nu_k\le t-1}$, we instead sample $\tilde{\bm I}(t)=(\tilde I_1,\ldots,\tilde I_K)$, where $\tilde I_k$ follows the posterior distribution of $\onesub{\nu_k\le t-1}$ given $\cF_{t-1}$. Under our convention, $\nu_k\le t-1$ is exactly the event that $X_{k,t}$ is post-change. {
    Conditional on the past, including previous draws, the \(\widetilde I_k(t)\) are independent across streams with \(\widetilde I_k(t)\sim\operatorname{Bernoulli}(\pi_{k,t})\).} Algorithm~\ref{alg:thompson} summarizes the procedure.}

}

\begin{algorithm2e}
  \caption{Thompson sampling Shiryaev detection}\label{alg:thompson}
  \DontPrintSemicolon
  
  Initialize $\delta_{k, t} = 0, \forall k,t$\;
  
  \For{$t=1,2, \ldots$}{
    \textbf{Sample} $\tilde{\bm I}$ with \rev{$\tilde I_k\sim\mathrm{Bernoulli}(\pi_{k,t})$ for each $k\in[K]$}\;
    
    \textbf{Select} the $n$ streams $Z_t$ with smallest losses $\mu_{k}(t ; R_{k,t-1}, \tilde I_k)$ \label{op1}\rev{, breaking loss ties by decreasing $R_{j,t-1}$ and remaining ties uniformly}\;
    
    \textbf{Observe} the data for streams from $Z_t$\;
    
    \If{$\max_{k\in[K]}R_{k,t} \ge A$}{
      \textbf{break}\;
    }
  }
\end{algorithm2e}

\begin{remark}
	In Algorithm~\ref{alg:thompson}, calculating $\mu_k(t;\cF_{t-1},\tilde I_k)$ may be costly. Fortunately, we need only its minimizer, not its value. We can therefore simplify the calculation by viewing $\mu_k(t)$ as a function of $R_{k,t-1}$ and $\tilde I_k$. \rev{Examples~\ref{ex:normal} and~\ref{ex:gamma} illustrate this simplification for Gaussian mean shifts and Gamma scale shifts, respectively.}
\end{remark}
\begin{example}[{Gaussian Mean Shift (Known Variance)}]\label{ex:normal}
	\rev{Let $f_k^i$ be the density of $\mathcal{N}(\theta_k^i,\sigma^2)$ for $k\in[K]$ and $i=0,1$}, where $\theta_k^0 < \theta_k^1$. \rev{When $(1+R_{k,t-1})/(1-p)<A$ for every $k$, the conditional loss $\mu_k(t)$ equals}
	\begin{equation*}
		\Phi \left( \frac{\sigma}{\theta_k^1 - \theta_k^0}\log \frac{A(1-p)}{1 + R_{k,t-1}} - \frac{\theta_k^1- \theta_k^0}{\sigma} \left(\tilde I_k (t) - \frac{1}{2}\right) \right),
	\end{equation*}
	where $\Phi$ is the cumulative distribution function for the standard normal distribution. Thus, we select the stream $k$ that minimizes this argument, given by
	\begin{equation*}
		\arg\min_{k \in [K]} \left\{ \frac{\sigma}{\theta_k^1 - \theta_k^0}\log \frac{A(1-p)}{1 + R_{k,t-1}} - \frac{\theta_k^1- \theta_k^0}{\sigma}\left(\tilde I_k (t) - \frac{1}{2}\right) \right\}.
	\end{equation*}
\end{example}

\begin{example}[Gamma Scale Shift (Known Shape)]\label{ex:gamma}
	\rev{Let $f_k^i$ be the density of $\operatorname{Gamma}(\alpha,\theta_k^i)$ for $k\in[K]$ and $i=0,1$}, where $\alpha$ is a known shape parameter and the scale parameters are $\theta_k^0 < \theta_k^1$. \rev{When $(1+R_{k,t-1})/(1-p)<A$ for every $k$, the conditional loss $\mu_k(t)$ equals}
	\begin{equation*}
		F_{\text{Gam}} \left( \left[ \frac{\theta_k^1 + \theta_k^0}{2(\theta_k^1 - \theta_k^0)} - \left( \tilde I_k (t) - \frac{1}{2} \right) \right] \left( \log \frac{A(1-p)}{1 + R_{k,t-1}} + \alpha \log \frac{\theta_k^1}{\theta_k^0} \right) ;\; \alpha, 1 \right),
	\end{equation*}
	where $F_{\text{Gam}}(x; \alpha, 1)$ is the cumulative distribution function for a standard Gamma distribution with shape $\alpha$ and scale $1$. Thus, we select the stream $k$ that minimizes the first argument, given by
	\begin{equation*}
          \arg\min_{k \in [K]} \left\{ \left[ \frac{\theta_k^1 + \theta_k^0}{2(\theta_k^1 - \theta_k^0)} - \left( \tilde I_k (t) - \frac{1}{2} \right) \right] \left( \log \frac{A(1-p)}{1 + R_{k,t-1}} + \alpha \log \frac{\theta_k^1}{\theta_k^0} \right) \right\}.
	\end{equation*}
\end{example}
\noindent \rev{The calculations for Examples~\ref{ex:normal} and~\ref{ex:gamma} are given in Appendix~\ref{sec:proofs-auxiliary}.}

\modCRD{We will also introduce a Greedy Algorithm.
  This is a Shiryaev version (involving $p > 0$ in the $R_{j,t}$ statistics) of
  a non-randomized version of the Shiryaev-Roberts procedure of
  \cite{zhang2022bandit}.
  Perhaps surprisingly, our theoretical guarantees apply also to the Greedy Algorithm.
  \begin{algorithm2e}
    \caption{Greedy Algorithm}\label{alg:greedy}
    At each $t = 1, 2, \ldots, $ select the $n$ streams $Z_t$ with largest
    $R_{Z_t,t-1}$. Ties may be broken arbitrarily.   The  alarm time is still given by $\cT(A)$ in \eqref{eq:T}.
  \end{algorithm2e}
}

\section{Theoretical Guarantees}
In this section, we will provide theoretical guarantees on the
\rev{false-alarm probability and conditional} average detection delay
for our algorithms.
We focus our theoretical analysis on the case $n=1$, i.e., when there is only
one observation at time $t$.
\rev{To study the cost of sampling unchanged streams, we consider the case
where only the first stream changes. Under the geometric prior in
\eqref{eq:prior},} $R_{k,0}\equiv0$.
\rev{For a later change at time $t$, conditional on the observed history
and $\cT>t$, the remaining procedure has the same law as
Algorithm~\ref{alg:thompson} initialized at $(R_{1,t},\ldots,R_{K,t})$,
with stream~1 changed and the other streams unchanged.}
\rev{Here we analyze the zero-initialized case,} where the first stream has
a change point $0$ and the remaining streams stay unchanged, i.e.,
$\nu^\star=(0,\infty,\ldots,\infty)$.
We let $\mP^\star(\cdot):=\mP(\cdot\mid\bm\nu=\nu^\star)$ and similarly
for $\E^\star$.
We will first provide \rev{a bound on the number of observations from
unchanged streams} under our Thompson sampling algorithm.
Then we will establish \rev{a bound on} the conditional average detection
delay $CADD^\star=\mE(\cT\mid\bm\nu=\nu^\star)$.

We first investigate the false alarm rate of our algorithms.
Recall  PFA$(\mc{T}(A)) := \PP(\mc{T}(A) \le \min_i \nu_i)$ (with $\bm\nu$ random). 
\begin{theorem}
	\label{thm:PFA}
	If we set $A = (1-\alpha) / \alpha p$, we have
        \modCRD{
          PFA$(\mc{T}(A)) \le         \alpha$
          for both Algorithm \ref{alg:thompson} and
          \ref{alg:greedy}.}
\end{theorem}
\noindent The proof is given in Appendix~\ref{sec:proofs-theorems}.

\begin{mainrevision}
  Next we provide a regret bound for
  \modCRD{Algorithms~\ref{alg:thompson} and \ref{alg:greedy}} in the
homogeneous setting. Fix $K\ge2$ and $0<p<1$. Write $Z_t$ for the stream
selected at time $t$, and let $\cT_k:=\sum_{t=1}^{\cT}\delta_{k,t}$ be
the number of observations from stream $k$ up to and including the alarm.
\begin{assumption}\label{hyp:cdf}
The pre- and post-change distributions are homogeneous across streams:
\(f_k^i=f_1^i\) for every \(k\in[K]\) and \(i=0,1\).
\rev{Write $\ell=f_1^1/f_1^0$ and $F^{(i)}=F_k^{(i)}$ for the common
  likelihood ratio and distribution functions, respectively. Let $\PP^{(i)}$
  and \(\E^{(i)}\)
denote probability and expectation under the density $f_1^i$.}
\end{assumption}

\begin{theorem}\label{thm:alg1}
  Under H\ref{hyp:cdf}, Algorithms~\ref{alg:thompson}
  \modCRD{and \ref{alg:greedy}}
  satisfy
\begin{equation}\label{eq:alg1}
 \E^\star\cT_k\le\frac1{1-\rho_p}+\frac{1-p}{p}+1,
 \qquad A\ge1,\quad k=2,\ldots,K,
\end{equation}
where \(\rho_p=\E^{(0)}\sqrt{1-p+p\ell(X)}<1\).
\end{theorem}

The proof is given in Appendix~\ref{sec:proofs-theorems}.
\begingroup\color{black}
Using the above regret bound, we can study the CADD. We decompose the
stopping time $\cT(A)\equiv\cT$ into the local times,
\begin{equation}\label{eq:T-decomp}
 \cT=\sum_{k=1}^K\cT_k,\qquad
 {\cT_k=\sum_{t=1}^{\cT}\delta_{k,t}}.
\end{equation}
Under $\bnu=\nu^\star$, we have $\cT=\cT_1+\cT_{-1}$ with regret
$\cT_{-1}:=\sum_{k\ne1}\cT_k$.
Consider the conditional average detection delay $\E^\star\cT$ under
$\nu^\star$ and note that $\E^\star\cT=\E^\star(\cT_1+\cT_{-1})$.
\endgroup
Write $I=\rev{\EE^\star\log\widetilde L_{1,1}}=D(f_1^1\Vert f_1^0)$ for the information in the changed stream, and let $o=-\log(1-p)$.
The following corollary gives a bound for
\modCRD{both Algorithms~\ref{alg:thompson} and \ref{alg:greedy}.}

\begin{corollary}\label{cor:cadd}
Under the assumptions of Theorem~\ref{thm:alg1}, suppose also that
$\rev{\E^\star[(\log\widetilde L_{1,1})^2]<\infty}$. As $A\to\infty$ %
\[
 \E^\star\cT(A)\le \frac{\log A}{I+o}+O(1),
\]
where the $O(1)$ term depends only on $K$, $p$, and the stream distributions.
\end{corollary}
The proof is given in Appendix~\ref{sec:proofs-theorems}.
\end{mainrevision}

\begin{mainrevision}
For comparison, define an oracle algorithm that knows the identity of the
changed stream and samples it at every time. Under $\bnu=\nu^\star$, it
always samples stream~1. It initializes and updates all statistics by
\eqref{eq:R_k} and stops by \eqref{eq:T} at the same threshold $A$ as
Algorithm~\ref{alg:thompson}. Denote its alarm time by $\cT^{\mathrm{or}}$.

\begin{remark}\label{rem:delay}
Under $\bnu=\nu^\star$, the oracle samples stream~1 at every time, so its
statistic for that stream recovers the single-stream Shiryaev procedure.
For $0<I<\infty$, its first-order expected delay is
\[
 \EE^\star\cT^{\mathrm{or}}\sim\frac{\log A}{I+o}
 \qquad(A\to\infty).
\]
\rev{Thus, under the assumptions of Corollary~\ref{cor:cadd}, the CADD upper
  bound for our sampling algorithms %
  matches the oracle's expected delay
to first order.}
\end{remark}
\end{mainrevision}

\modCRD{It is interesting and somewhat unexpected that our bounds apply to the non-random (greedy) procedure, in addition to the Shiryaev procedure.  This is perhaps surprising, or at least points to a way that active sampling for changepoint detection is different than for other problems: the exploration from the Thompson sampling procedure is not crucial for its success (which is of course quite distinct from other bandit settings).  \cite{zhang2022bandit} introduce  ad-hoc randomness into their procedure; and we developed a Shiryaev procedure to have a more principled approach to the sampling randomness.  However it may turn out that the randomness is not very important or necessary in fact.}

\section{Simulation Studies}
In this section, we study the performance of various algorithms by simulation. We consider the Thompson sampling algorithm (Algorithm~\ref{alg:thompson}),  the TSSRP algorithm of  \cite{zhang2022bandit} which is the limit version of the Thompson sampling algorithm,
 the Greedy Algorithm (Algorithm~\ref{alg:greedy}), and also an oracle algorithm.
Recall that TSSRP is an algorithm based on Shiryaev-Roberts statistics $R_{k,t,0}$ in (\ref{eq:R_k}) as $p\to0$.  \cite{zhang2022bandit}
introduce a randomized scheme involving this statistic to select the arms to observe. We compare our algorithm for different values of prior parameter $p$.
To investigate the performance of our stream selection, we also do comparisons with the non-random greedy algorithm,
and the oracle algorithm, which always selects the (unknown in practice) arm that has the earliest change point. For better comparison, the non-random algorithm and the oracle algorithm are using the same Shiryaev statistics $R_{k,t,p}$ and the same stopping criterion with the same stopping time threshold $A$ as in our algorithm. Note that using that value of $A$ will  not necessarily be optimal for those two procedures.
{We use the same value of $A$ and same stopping criterion as in our algorithm, in order to only focus on investigating the performance of our algorithm without randomness, and how the selection procedure affects the average detection delay.}
For the simulation, we consider $K$ streams with the same pre-change distribution $N(0,1)$ and post-change distribution $N(1,1)$.

In Subsection~\ref{sec:vari-numb-chang} we will let the number of changed streams vary;
in Subsection~\ref{sec:vari-valu-thresh} we will consider performance as $A$ (or rather, $\log A$) varies. For both of those studies we will consider the average detection delay in the frequentist or conditional setup where the changed (and unchanged) streams are non-random. 
Then in Subsection~\ref{sec:simu:bayesian} we will consider the Bayesian average detection delay where the change-points are random.

\subsection{Various number of changed streams} \label{sec:vari-numb-chang}
\begin{figure}[h]
   \centering
   	\includegraphics[width=0.3\textwidth]{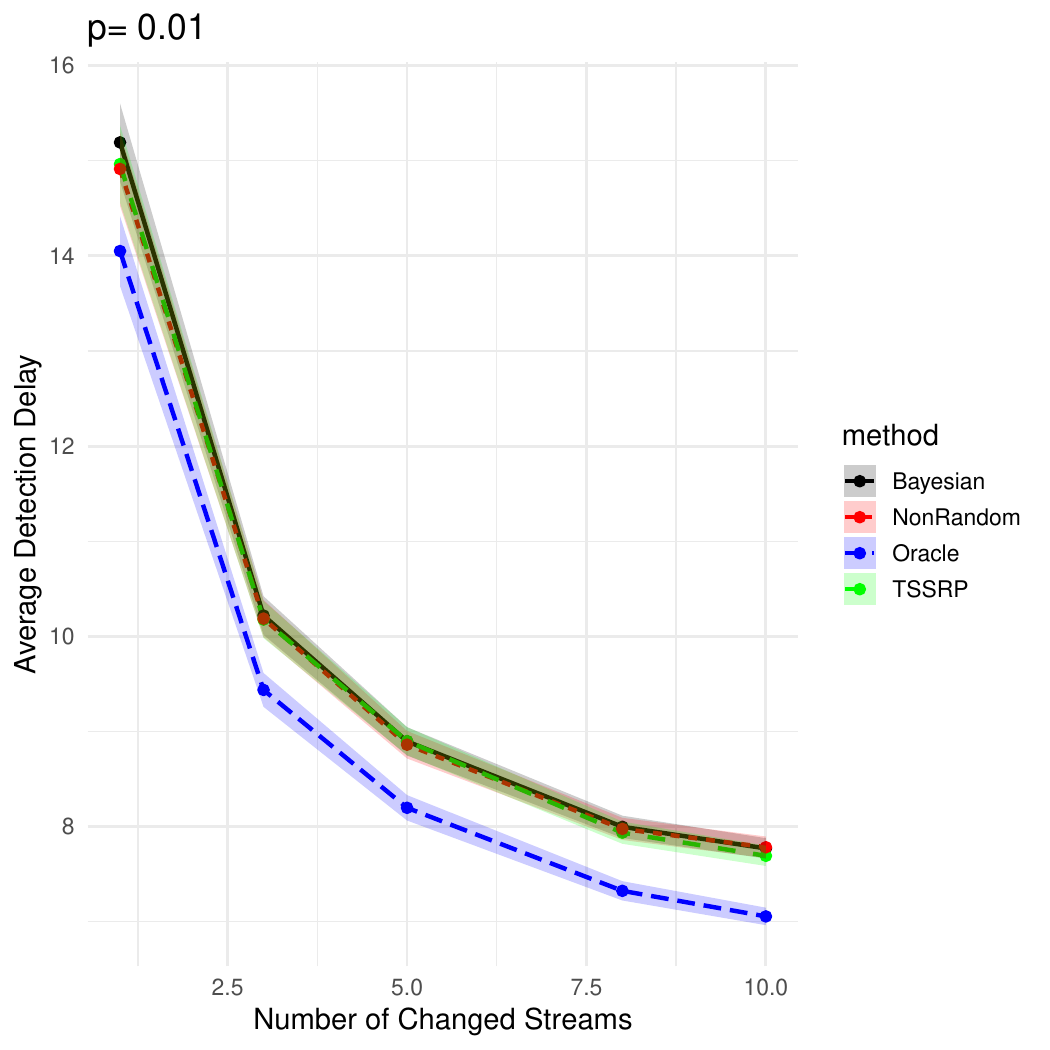}
	\includegraphics[width=0.3\textwidth]{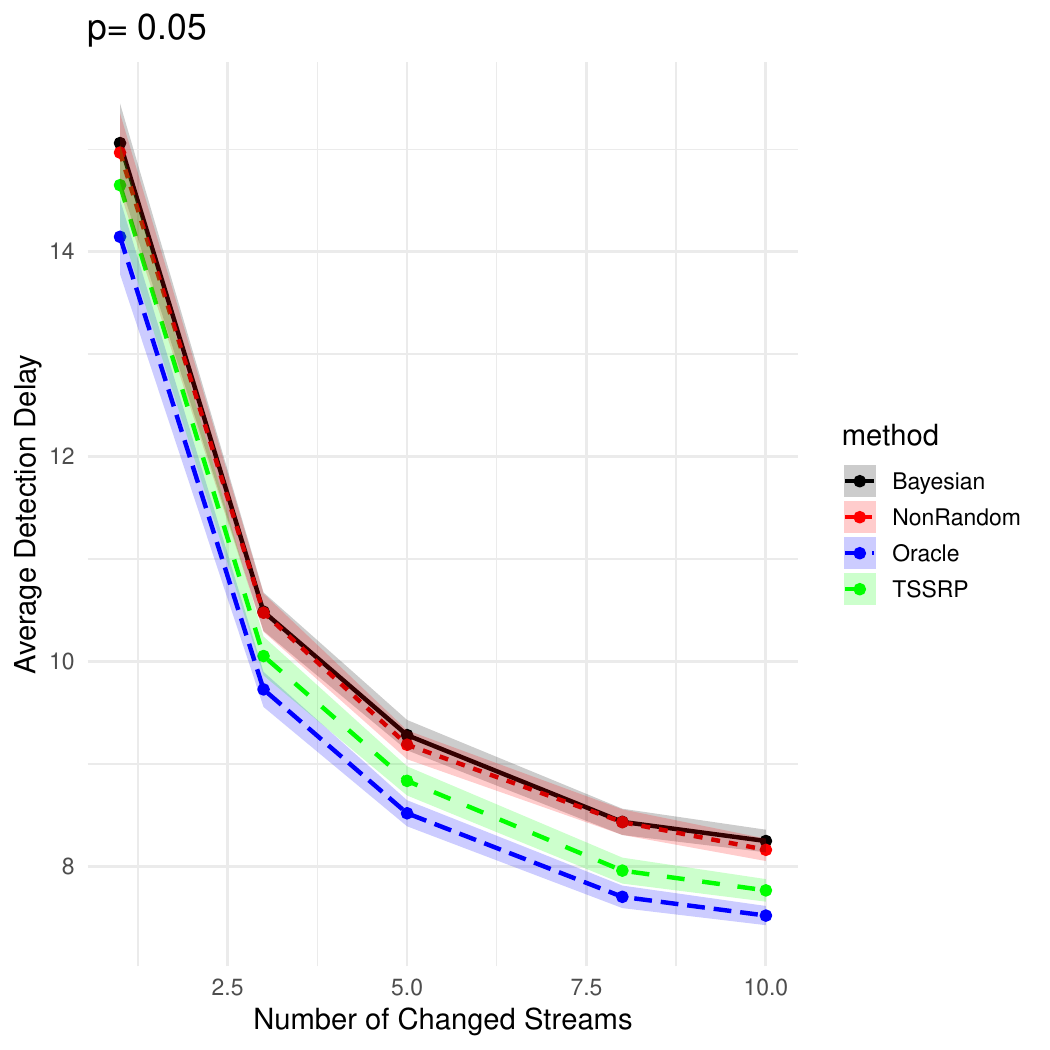}
	\includegraphics[width=0.3\textwidth]{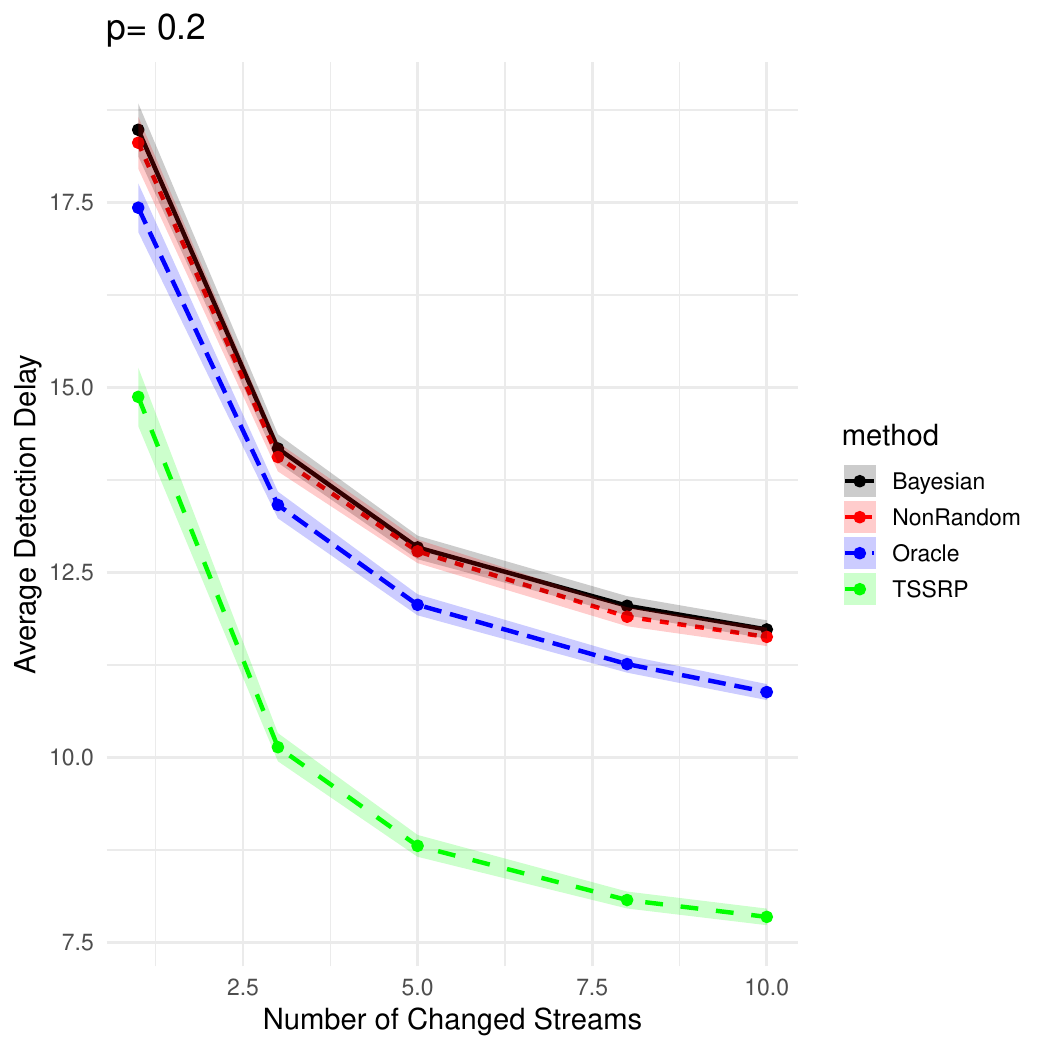}
	\vspace{-2mm}
	\caption{Conditional average detection delay for various number of changed streams}
	\label{fig:1}
\end{figure}

In this section, we evaluate the performance of all algorithms with different numbers of changed streams out of $K = 20$ streams. We set $n=10$, i.e. we always observe $10$ streams at time $t$. We assume all the change points happen at $t=0$, which is the worst case, and we report the average detection delays for all algorithms. To compare among all the algorithms in the simulation, we determine the threshold $A$ by achieving the same Average Run Length to False Alarm ${ARL}_0 = 200$ when there is no change point, i.e., $v_k = \infty$, for all $k$. For each simulation result, we run $1000$ Monte Carlo repetitions. See Figure \ref{fig:1} for the results of average detection delay. 

When $p$ is very small, we observe that our algorithm behaves similarly to TSSRP and to the non-random algorithm (directly selecting arms based on Shiryaev statistics).
When $p$ is larger, the Thompson sampling algorithm has worse detection delay than TSSRP, which is not particularly surprising since a Bayesian algorithm is expected to be optimal for the Bayesian average detection delay rather than the conditional average detection delay. We present the results of Bayesian version in Section \ref{sec:simu:bayesian}.

\subsection{Various values of threshold} \label{sec:vari-valu-thresh}
\begin{figure}[h]
  \centering
  \includegraphics[width=0.3\textwidth]{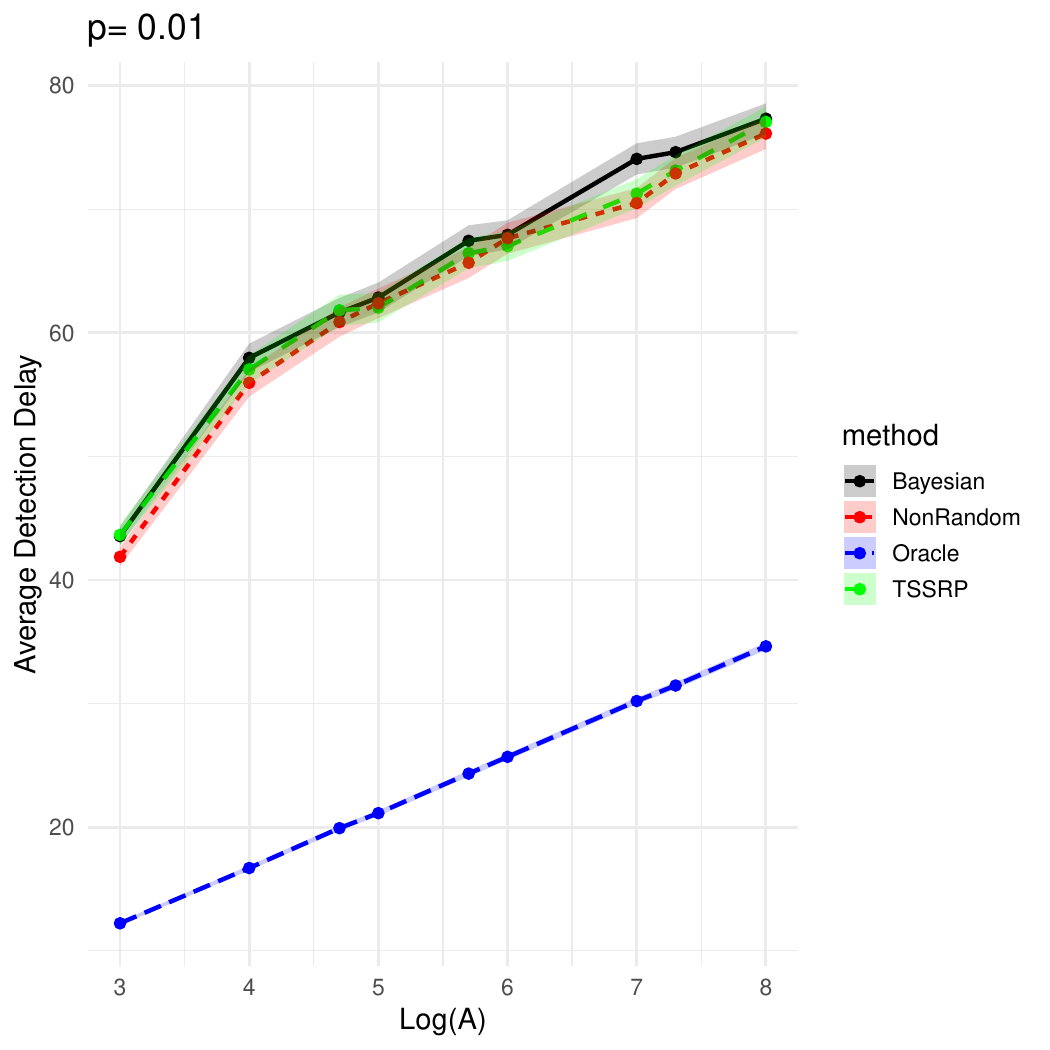}
  \includegraphics[width=0.3\textwidth]{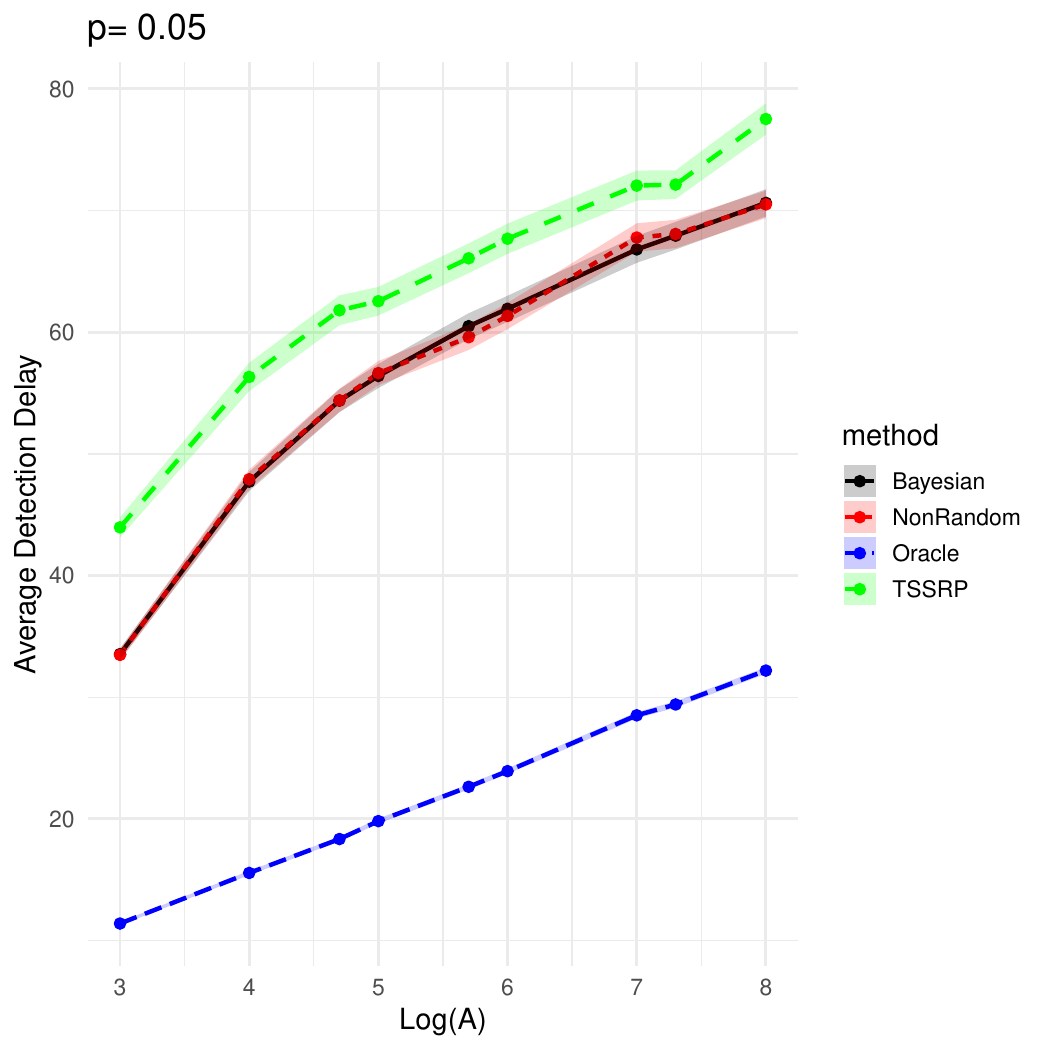}
  \includegraphics[width=0.3\textwidth]{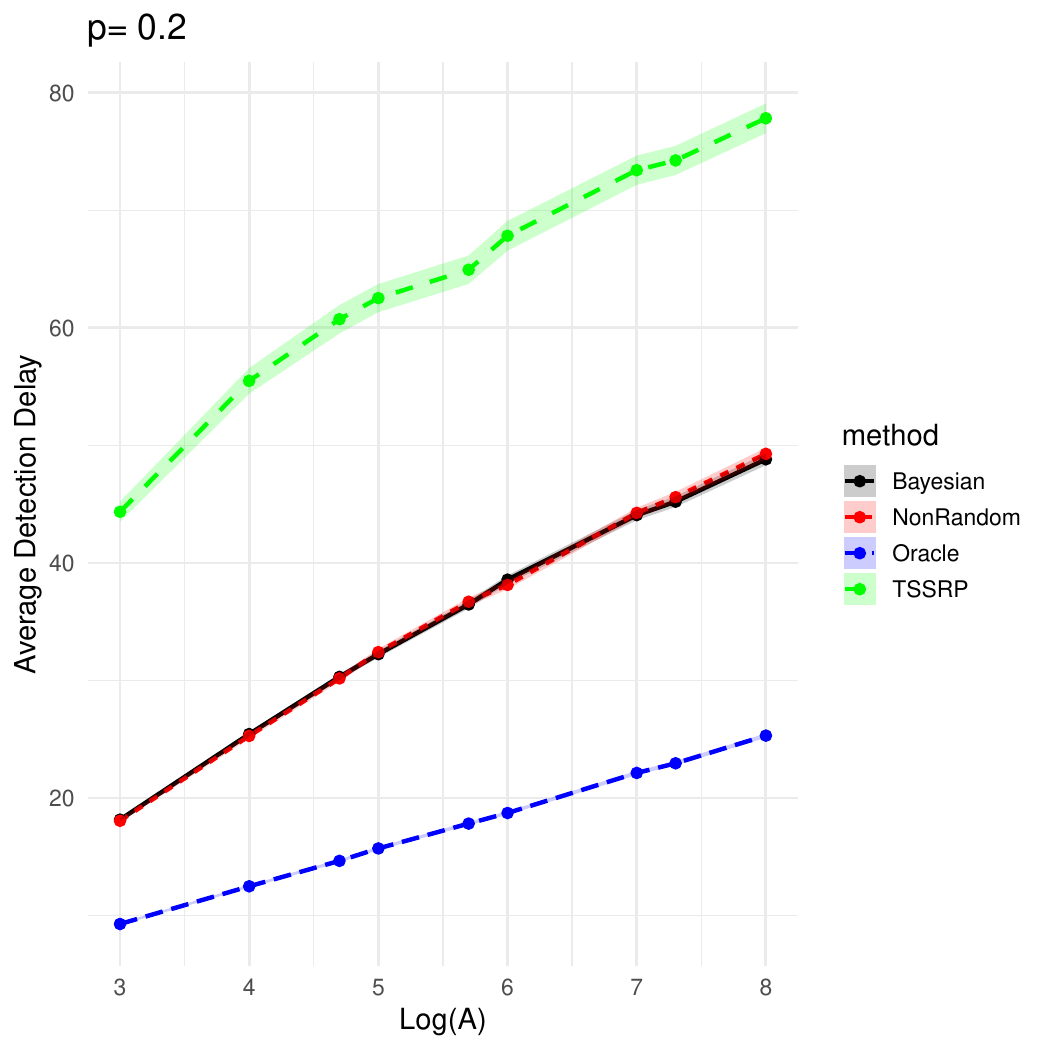}
  \vspace{-2mm}
  \caption{Conditional average detection delay for various values of threshold}
   \label{fig:2}
 \end{figure}

In this section, we evaluate the performance of our algorithm for different values of threshold. We assume all the change points happen at $t=0$ as in previous section and we report the average detection delays for all algorithms in the following cases. 
We run the simulation under the following settings. We consider the case where only the first stream changes at time $t=0$ and we observe one stream at each time $t$. For each simulation result, we run $5000$ Monte Carlo repetitions. In Figure \ref{fig:2}  we present plots of the conditional average detection delay under this scenario. 

 We observe that the average detection delay for all algorithms seems to be linear in $\log(A)$, when $A$ is large. The linearity for the oracle algorithm (blue line) aligns with the theory for single-stream change point detection \citep{Tartakovsky_Nikiforov_Basseville_2019}.

 \subsection{Bayesian Average Detection Delay}\label{sec:simu:bayesian}
\begin{figure} %
	\centering
	\includegraphics[width=0.3\textwidth]{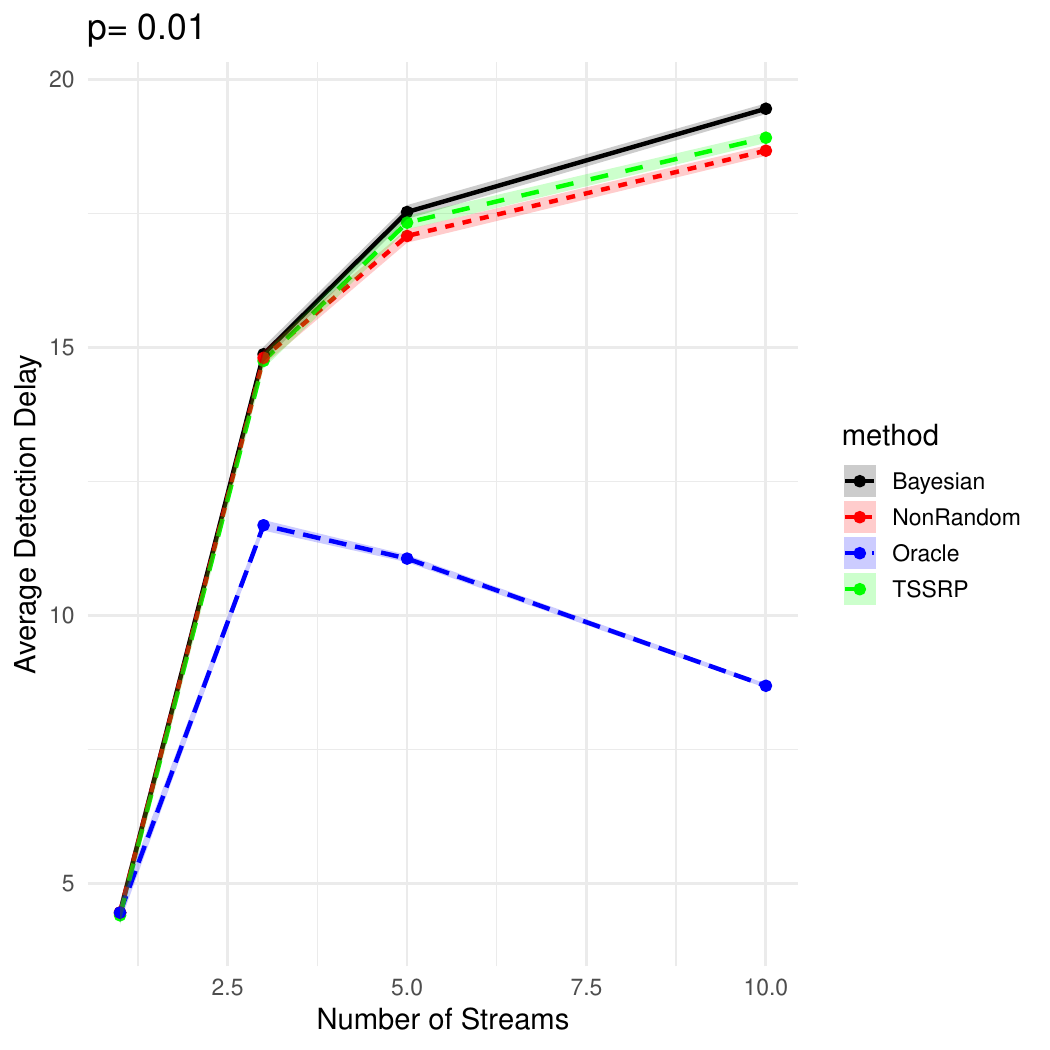}
	\includegraphics[width=0.3\textwidth]{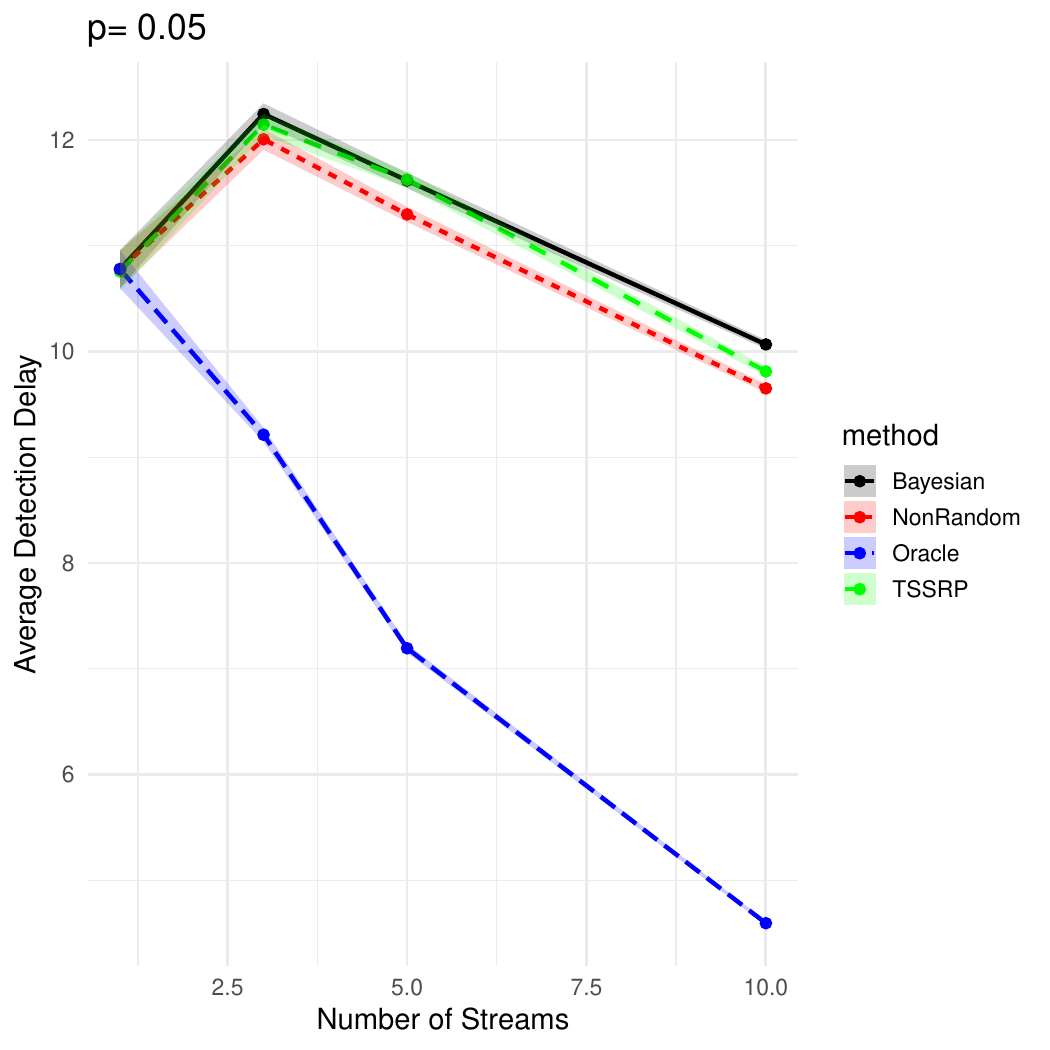}
	\includegraphics[width=0.3\textwidth]{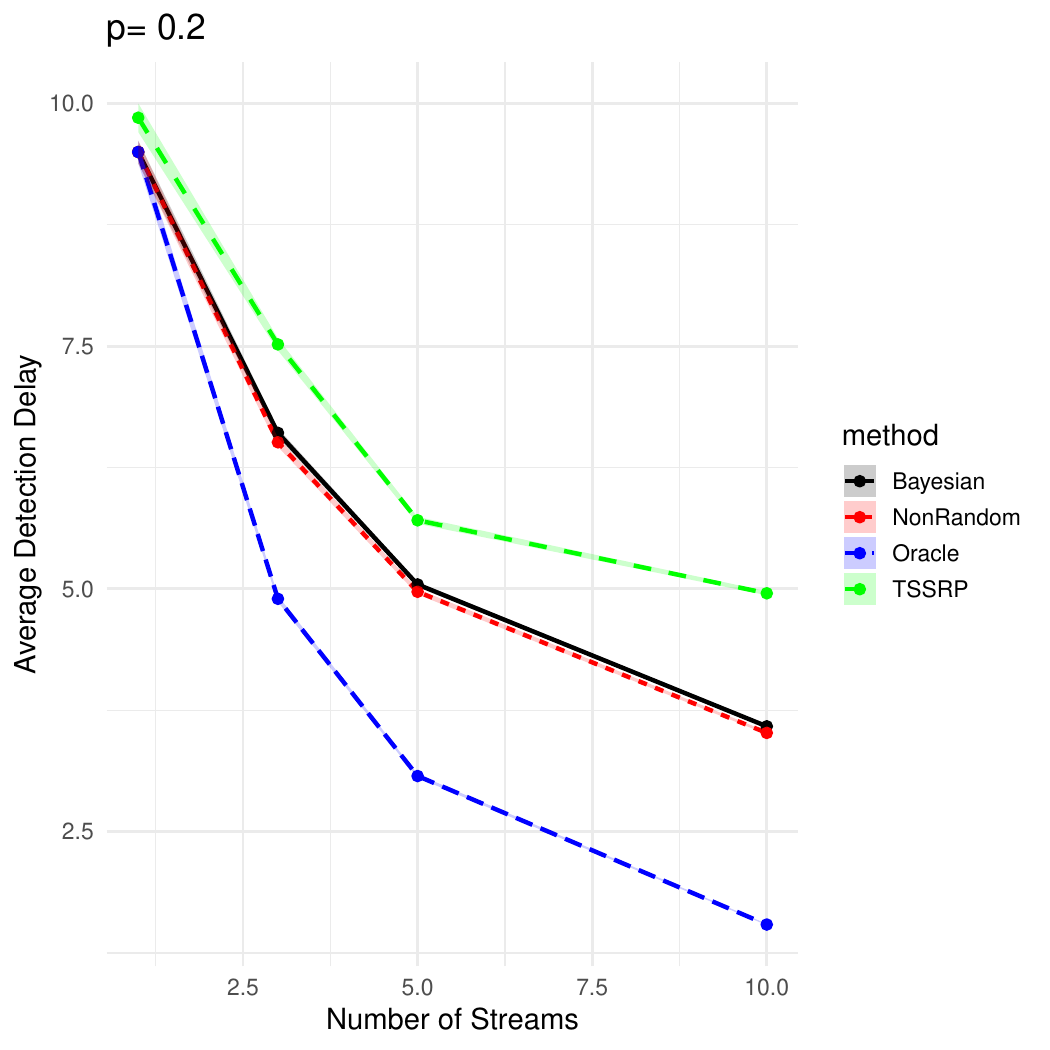}
	\vspace{-2mm}
	\caption{Bayesian average detection delay for various number of streams}
	\label{fig:3}
\end{figure}

 In this section, we evaluate the performance of our algorithm under the Bayesian setup in Section \ref{sec:multiple:streams:setup}. We use independent geometric prior with success probability $p$ for the change points $\nu$. We consider different number of streams, $K = 1,3,5, 8, 10$. We set $n=1$, i.e. we always observe $1$ stream at each time $t$. We determine the threshold $A$ by achieving False alarm rate $0.0001/p$, where $p$ is the success probability of prior distribution. We use grid search and isotonic regression to find $A$. We run the simulation with $5000K$ Monte Carlo repetitions. In Figure \ref{fig:3} we present plots of the Bayesian average detection delay under this scenario.
When $p$ is small, the Bayesian algorithm behaves similarly to TSSRP. When $p$ is large, the Bayesian algorithm will perform better than TSSRP in terms of the Bayesian risk. The difference between our Bayesian algorithm and the oracle algorithm will grow when we increase of number of streams. This is because the stream selection will become harder when we have more streams.
The non-random algorithm  performs similarly to %
the Bayesian algorithm.

 \section{Conclusions}
 We have presented here a new Bayesian (Shiryaev-type) algorithm for sampling control based on independent geometric priors, which is related to the Shiryaev-Roberts-type procedure of \cite{zhang2022bandit},
 \modCRD{and we have established some of the theoretical characteristics of this procedure, namely a Bayesian false-alarm bound and a bound on the CADD.}
 These procedures have the benefit that they can be applied to sampling from more than just one stream at a time, and they provide a ranking of the importance of the streams.
 \modCRD{Dependence on small $p$ and delays for later change times may be of interest for future research investigation, since our CADD bound is specific to the case where change occurs at time zero.}
Another area for future research is the question of how to do optimal sampling when the different streams are dependent, as happens often in practice.

%% file: include-tex/appendix.tex
\begingroup\color{black}\hypersetup{allcolors=black}
\section{Proofs of the proposition, examples, and lemma}\label{sec:proofs-auxiliary}

\begingroup
\renewcommand{\proofname}{Proof of Proposition~\ref{prop:nu:posterior}}
\begin{proof}
  Similarly as in single stream case, we can use Bayes' formula to derive
  \begin{align*}
    \mP(\nu_k < t|\cF_t)  = \frac{R_{k,t}}{R_{k,t}+ 1/p}.
  \end{align*}
  Since
  \begin{align*}
    \mP(\nu_k \le t|\cF_t) = \mP(\nu_k < t|\cF_t) + \mP(\nu_k = t|\nu_k \ge t ) \mP(\nu_k \ge t|\cF_t)
  \end{align*}
  we have
  \begin{align*}
    \mP(\nu_k \le t|\cF_t) = \frac{R_{k,t}+1}{R_{k,t}+ 1/p},
  \end{align*}
  as was desired.
\end{proof}
\endgroup

\begingroup
\renewcommand{\proofname}{Proof of Example~\ref{ex:normal}}

\begin{proof}
Suppose \((1+R_{k,t-1})/(1-p)<A\) for every \(k\).
Write \(x_{k,t}=\log\{A(1-p)/(1+R_{k,t-1})\}\) and \(i=\widetilde I_k(t)\).
Put \(\Delta_k=\theta_k^1-\theta_k^0>0\). Under \(f_k^i\), write
\(X_{k,t}=\theta_k^i+\sigma Z\) with \(Z\) standard normal. Then
\[
 \log L_{k,t}
 =\frac{\Delta_k}{\sigma^2}
    \left(X_{k,t}-\frac{\theta_k^1+\theta_k^0}{2}\right)
 =\frac{\Delta_k}{\sigma}Z+
     \left(i-\tfrac12\right)\frac{\Delta_k^2}{\sigma^2}.
\]
By \eqref{eq:cond:exp:loss},
\[
 \mu_k(t)=\Phi\bigl(\sigma x_{k,t}/\Delta_k
 -(i-\tfrac12)\Delta_k/\sigma\bigr).
\]
Since \(\Phi\) is strictly increasing, minimizing this probability
is equivalent to minimizing its argument.
\end{proof}
\endgroup

\begingroup
\renewcommand{\proofname}{Proof of Example~\ref{ex:gamma}}

\begin{proof}
Use the same condition and notation $x_{k,t}$ and $i$ as in
the proof of Example~\ref{ex:normal}. Under \(f_k^i\),
\(Y=X_{k,t}/\theta_k^i\) has the \(\operatorname{Gamma}(\alpha,1)\) law.
Then
\[
 \log L_{k,t}
 =-\alpha\log(\theta_k^1/\theta_k^0)
   +(1/\theta_k^0-1/\theta_k^1)\theta_k^iY .
\]
Since \(\theta_k^1>\theta_k^0\), the event \(\{\log L_{k,t}<x_{k,t}\}\)
is equivalent to
\[
 Y<
 \left[\frac{\theta_k^1+\theta_k^0}{2(\theta_k^1-\theta_k^0)}
             -\left(i-\tfrac12\right)\right]
 \left[x_{k,t}+\alpha\log(\theta_k^1/\theta_k^0)\right].
\]
The first factor equals
\(1/\{\theta_k^i(1/\theta_k^0-1/\theta_k^1)\}\) for both \(i=0\) and \(i=1\).
The threshold for $Y$ is positive since $x_{k,t}>0$.
Taking probabilities and using the strict increase of
$F_{\text{Gam}}(\cdot;\alpha,1)$ on $(0,\infty)$ gives the loss and its minimizers.
\end{proof}
\endgroup

\begingroup\color{black}\hypersetup{allcolors=black}
\begin{lemma}\label{lem:potential}
Under the setup of Theorem~\ref{thm:alg1}, fix $k\ge2$ and let
\[
 U_{k,t}=\sqrt{\frac{1+pR_{k,t}}{1+pR_{1,t}}}.
\]
Then
\[
 \E^\star\sum_{t=1}^{\cT}U_{k,t-1}\one_{\{Z_t=k\}}
 \le\frac{1}{1-\rho_p},\qquad
 \E^\star\sum_{t=1}^{\cT}\one_{\{\widetilde I_1(t)=0\}}
 \le\frac{1-p}{p},
\]
where $\rho_p=\E^{(0)}\sqrt{1-p+p\ell(X)}$
\modCRD{and where the first inequality holds for both Algorithm \ref{alg:thompson} and \ref{alg:greedy}.}
\end{lemma}

\begin{proof}
The initial value is $U_{k,0}=1$, and the update gives
\[
 \frac{1+pR_{j,t}}{1+pR_{j,t-1}}
 =\frac{1-\pi_{j,t}+\pi_{j,t}L_{j,t}}{1-p},
 \qquad \pi_{j,t}\ge p.
\]
Condition on $\cH_t=\sigma(\cF_{t-1},\widetilde{\bm I}(t),Z_t)$ \modCRD{(where $\widetilde{\bm I}(t)$ will be ignored in Algorithm 2).}
For $0\le u\le1$, let
\[
 h_k(u)=\E^{(0)}\sqrt{1-u+u\ell(X)}.
\]
The function $h_k$ is concave, with $h_k(0)=1$ and $h_k(u)\le1$ by
Jensen's inequality and \(\E^{(0)}\ell(X)=1\). Hence $h_k$ is nonincreasing on $[0,1]$.
If $Z_t=k$, since $\pi_{k,t}\ge p$,
\[
 \E^\star\left[\frac{U_{k,t}}{U_{k,t-1}}\,\middle|\,\cH_t\right]
 =h_k(\pi_{k,t})\le h_k(p)=\rho_p<1.
\]
If $Z_t=1$, then
\[
 \frac{U_{k,t}}{U_{k,t-1}}
 =(1-\pi_{1,t}+\pi_{1,t}\ell(X_{1,t}))^{-1/2}.
\]
For fixed $0\le u\le1$, Cauchy--Schwarz and concavity of
$z\mapsto z/(1-u+uz)$ give
\[
\begin{aligned}
 \left[\E^{(1)}(1-u+u\ell(X))^{-1/2}\right]^2
 &\le\E^{(1)}(1-u+u\ell(X))^{-1}\\
 &=\E^{(0)}\frac{\ell(X)}{1-u+u\ell(X)}\le1.
\end{aligned}
\]
Taking $u=\pi_{1,t}$ conditional on $\cH_t$ gives
$\E^\star[U_{k,t}/U_{k,t-1}\mid\cH_t]\le1$.
If
\(Z_t\notin\{1,k\}\), then \(U_{k,t}=U_{k,t-1}\).
Thus combining three cases,
\[
 \E^\star[U_{k,t}-U_{k,t-1}\mid\cH_t]
 \le-(1-\rho_p)U_{k,t-1}\one_{\{Z_t=k\}}.
\]
The event $\{\cT\ge t\}$ is $\cF_{t-1}$-measurable, so it is known before the current observation.
Summing the conditional decrease up to $N\wedge\cT$ gives
\[
 (1-\rho_p)\E^\star\sum_{t=1}^{N\wedge\cT}
 U_{k,t-1}\one_{\{Z_t=k\}}
 \le 1-\E^\star U_{k,N\wedge\cT}\le1.
\]
Since the summands are nonnegative, monotone convergence gives
\[
 \E^\star\sum_{t=1}^{\cT}U_{k,t-1}\one_{\{Z_t=k\}}
 =\lim_{N\to\infty}\E^\star\sum_{t=1}^{N\wedge\cT}
 U_{k,t-1}\one_{\{Z_t=k\}}
 \le\frac{1}{1-\rho_p}.
\]
Continue the algorithm after the alarm with  posterior draws. Then
\[
\begin{aligned}
 \E^\star((1+pR_{1,t})^{-1}\mid\cH_t)
 &\le(1-p)(1+pR_{1,t-1})^{-1},\\
 \PP^\star(\widetilde I_1(t)=0\mid\cF_{t-1})
 &=(1-p)(1+pR_{1,t-1})^{-1}.
\end{aligned}
\]
Hence $\E^\star(1+pR_{1,t})^{-1}\le(1-p)^t$.
Thus
\[
 \E^\star\sum_{t=1}^{\cT}\one_{\{\widetilde I_1(t)=0\}}
 \le \sum_{t\ge1}(1-p)\E^\star (1+pR_{1,t-1})^{-1}
 \le \sum_{t\ge1}(1-p)^t=\frac{1-p}{p}.
\]
\end{proof}
\endgroup

\endgroup

\section{Proofs of theorems}\label{sec:proofs-theorems}

\begingroup\color{black}\hypersetup{allcolors=black}
\renewcommand{\proofname}{Proof of Theorem~\ref{thm:PFA}}
\begin{proof}
  \modCRD{Let $\tilde k$ be the index that (first) alarms on the event
    $\{\cT<\infty\}$.
    We then (on     $\{\cT<\infty\}$)  have  $R_{\tilde{k},t}\ge A$ %
     so Proposition~\ref{prop:nu:posterior} gives
     $\PP(\nu_{\tilde k} \ge t\mid\cF_t)=(1+pR_{{\tilde k},t})^{-1}\le(1+pA)^{-1}$.
     Since
    $\{\cT\le\min_i\nu_i\}\subset\{\cT\le\nu_{\tilde k}\}$,
\[
 \PP(\cT\le\min_i\nu_i)
 \le\PP(\cT\le\nu_{\tilde k})
 =\sum_{t\ge1}\sum_{k=1}^K
   \EE\bigl[\one_{\{\cT=t,\,\tilde k=k\}}\,\PP(\nu_k\ge t\mid\cF_t)\bigr]
 \le\frac{1}{1+pA},
\]
which equals $\alpha$ when $A=(1-\alpha)/(\alpha p)$.}
\end{proof}
\endgroup

\begingroup\color{black}\hypersetup{allcolors=black}
\renewcommand{\proofname}{Proof of Theorem~\ref{thm:alg1}}
\begin{proof}
Note that 
\begin{align}\label{eq:decomp_T}
	\E^\star\cT_k
	&\le \E^\star\sum_{t=1}^{\cT-1}\one_{\{Z_t=k,\,\widetilde I_1(t)=1\}} + 1+\E^\star\sum_{t=1}^{\cT}\one_{\{\widetilde I_1(t)=0\}}
\end{align}
To bound the first term,
fix $k\ge2$, and let $y_{j,t}=A(1-p)/(1+R_{j,t-1})$ for each stream $j$. When $t < \cT$,
if $y_{j,t}\le1$ for some $j$,
leaving stream $j$ unobserved gives zero loss.
The algorithm therefore selects a zero-loss action and stops at time $t$ almost surely, contradicting $t<\cT$.
Thus,
when $t < \cT$, we
have $y_{j,t}>1$ for every $j$, almost surely. At time $t<\cT$, the  loss for
selecting $j$ is $F^{(\widetilde I_j(t))}(y_{j,t})$. Recall that $\ell(x)=f_1^1(x)/f_1^0(x)$. Since
$\E^{(0)}(\ell(X)-1)=0$, for $x>1$ we have
\[
\begin{aligned}
 F^{(1)}(x)-F^{(0)}(x)
 &=\E^{(0)}[(\ell(X)-1)\one_{\{\ell(X)<x\}}]\\
 &=-\E^{(0)}[(\ell(X)-1)\one_{\{\ell(X)\ge x\}}]\le0.
\end{aligned}
\]
If $Z_t=k$ and $\widetilde I_1(t)=1$, suppose $R_{k,t-1}<R_{1,t-1}$. Then $y_{k,t}>y_{1,t}$ and
\[
 \mu_1(t)=F^{(1)}(y_{1,t})
 \le F^{(1)}(y_{k,t})
 \le\mu_k(t)\le\mu_1(t).
\]
Thus $\mu_k(t)=\mu_1(t)$, contradicting the tie-breaking rule. Hence
$y_{k,t}\le y_{1,t}$, or $R_{k,t-1}\ge R_{1,t-1}$, so $U_{k,t-1}\ge1$.

By \eqref{eq:decomp_T} and Lemma~\ref{lem:potential},
\[
\begin{aligned}
 \E^\star\cT_k
 &\le \E^\star\sum_{t=1}^{\cT}U_{k,t-1}\one_{\{Z_t=k\}}
    +\E^\star\sum_{t=1}^{\cT}\one_{\{\widetilde I_1(t)=0\}}+1\\
 &\le \frac{1}{1-\rho_p}+\frac{1-p}{p}+1.
\end{aligned}
\]
\modCRD{This proves \eqref{eq:alg1} for Algorithm~\ref{alg:thompson}
  and for Algorithm~\ref{alg:greedy}; for Algorithm~\ref{alg:greedy}, if
  $Z_t = k$ then $R_{k,t-1}=\max_{j\in[K]}R_{j,t-1}\ge R_{1,t-1}$, implying
  that $U_{k,t-1}\ge 1$. Thus, again
  $\cT_k=\sum_{t=1}^{\cT}\one_{\{Z_t=k\}}
  \le\sum_{t=1}^{\cT}U_{k,t-1}\one_{\{Z_t=k\}},$ so the application of  Lemma~\ref{lem:potential} in the previous display
  yields the bound (and the $(1-p)/p$ term is not needed).} 
  \end{proof}
\endgroup

\begingroup\color{black}\hypersetup{allcolors=black}

\renewcommand{\proofname}{Proof of Corollary~\ref{cor:cadd}}
\begin{proof}
By Theorem~\ref{thm:alg1}, we have $\EE^\star(\cT_{-1})\le O(1)$
as $A\to\infty$ for fixed $K$.
By the decomposition \eqref{eq:T-decomp}, it remains only to consider $\cT_1$.
We reindex as follows. Let $\tau_k$ be the time of the $k$th observation
from stream~1, for $k\le\cT_1$. Let $(\xi_i)_{i\ge1}$ be i.i.d.\ post-change log likelihood ratios,
with $\xi_i=\log\widetilde L_{1,\tau_i}$ for $i\le\cT_1$. Let
\[
 S_{1,k,j}^{\mathrm r}:=(\tau_k-\tau_j+1)o+\sum_{i=j}^k\xi_i,
\]
which equals
$\sum_{i=j}^k\xi_i+(k-j+1)o+(\tau_k-\tau_j-(k-j))o$,
where $(\tau_k-\tau_j-(k-j))o\ge0$. Thus
\[
 S_{1,k,j}^{\mathrm r}\ge\check S_{1,k,j}
 :=\sum_{i=j}^k\xi_i+(k-j+1)o,
\]
and $\check R_{1,k}:=\sum_{i=1}^k\exp\{\check S_{1,k,i}\}$
is distributed as a single-stream Shiryaev statistic based on $k$
(rather than $\tau_k$) i.i.d.\ observations. Then since
\[
 \check R_{1,k}\le R_{1,k}^{\mathrm r}:=R_{1,\tau_k},
 \qquad k\le\cT_1,
\]
we have that the number of observations from stream~1 up to the global
alarm satisfies
\[
 \cT_1\le\check\cT(A):=\inf\{k\ge1:\check R_{1,k}\ge A\},
\]
also when another stream triggers the alarm. Since
$\check R_{1,k}\ge\exp\{\sum_{i=1}^k(\xi_i+o)\}$, $\check\cT(A)$ is
bounded by the first time this random walk exceeds $\log A$.
Its increments have positive mean $I+o$ and finite second moment.
Lorden's mean overshoot bound \citep{lordenExcessBoundary1970} and
Wald's identity therefore give
\[
 \EE^\star\cT_1\le\EE^\star\check\cT(A)
 \le\frac{\log A}{I+o}+O(1).
\]
Together with the bound on $\EE^\star\cT_{-1}$, this proves the result.
\end{proof}
\endgroup

%% file: p_sequentialanalysis.bbl
\begin{thebibliography}{18}
\newcommand{\enquote}[1]{``#1''}
\providecommand{\natexlab}[1]{#1}
\providecommand{\url}[1]{\normalfont{#1}}
\providecommand{\urlprefix}{}

\bibitem[Agrawal and Goyal(2013)]{pmlr-v31-agrawal13a}
Agrawal, Shipra, and Navin Goyal. 2013. ``Further Optimal Regret Bounds for
  Thompson Sampling.'' In \emph{Proceedings of the Sixteenth International
  Conference on Artificial Intelligence and Statistics},  edited by Carlos~M.
  Carvalho and Pradeep Ravikumar, Vol.~31 of \emph{Proceedings of Machine
  Learning Research}, Scottsdale, Arizona, USA, 29 Apr--01 May, 99--107. PMLR.
  \urlprefix\url{https://proceedings.mlr.press/v31/agrawal13a.html}.

\bibitem[Basseville and Nikiforov(1993)]{bassevilleDetectionAbruptChanges1993}
Basseville, Mich{\`e}le, and Igor'~Vladimirovi{\v c} Nikiforov. 1993.
  \emph{Detection of Abrupt Changes: Theory and Application}. Prentice {{Hall}}
  Information and System Sciences Series. Englewood Cliffs (N.J.): Prentice
  Hall.

\bibitem[Bubeck and {Cesa-Bianchi}(2012)]{bubeckRegretAnalysisStochastic2012}
Bubeck, S{\'e}bastien, and Nicol{\`o} {Cesa-Bianchi}. 2012. ``Regret
  {{Analysis}} of {{Stochastic}} and {{Nonstochastic Multi-armed Bandit
  Problems}}.'' \emph{Foundations and Trends\textregistered{} in Machine
  Learning} 5. https://doi.org/{10.1561/2200000024}.

\bibitem[Doss et~al.(2025)]{dossWastewaterMeasuresSARSCoV22025}
Doss, Charles~R, Mark~J Osborn, Stacey Stark, Joshua Rhein, Jacalynn
  Donkersgoed, Donna Budde, Shannon Champeau, et~al. 2025. ``Wastewater
  {{Measures}} of {{SARS-CoV-2 Accurately Predict Frequency}} of {{Symptomatic
  Infections}} in the {{Community}}.'' \emph{The Journal of Infectious
  Diseases} 232 (3): e459--e465. https://doi.org/{10.1093/infdis/jiaf242}.

\bibitem[Lai and Robbins(1985)]{laiAsymptoticallyEfficientAdaptive1985}
Lai, T.L, and Herbert Robbins. 1985. ``Asymptotically Efficient Adaptive
  Allocation Rules.'' \emph{Adv. Appl. Math.} 6 (1): 4--22.
  https://doi.org/{10.1016/0196-8858(85)90002-8}.

\bibitem[Lai(1995)]{laiSequentialChangepointDetection1995}
Lai, Tze~Leung. 1995. ``Sequential {{Changepoint Detection}} in {{Quality
  Control}} and {{Dynamical Systems}}.'' \emph{Journal of the Royal Statistical
  Society: Series B (Methodological)} 57 (4): 613--644.
  https://doi.org/{10.1111/j.2517-6161.1995.tb02052.x}.

\bibitem[Liu, Mei, and Shi(2015)]{liuAdaptiveSamplingStrategy2015}
Liu, Kaibo, Yajun Mei, and Jianjun Shi. 2015. ``An {{Adaptive Sampling
  Strategy}} for {{Online High-Dimensional Process Monitoring}}.''
  \emph{Technometrics} 57 (3): 305--319.
  https://doi.org/{10.1080/00401706.2014.947005}.

\bibitem[Lorden(1971)]{lordenProceduresReactingChange1971}
Lorden, G. 1971. ``Procedures for {{Reacting}} to a {{Change}} in
  {{Distribution}}.'' \emph{The Annals of Mathematical Statistics} 42 (6):
  1897--1908.

\bibitem[Lorden(1970)]{lordenExcessBoundary1970}
Lorden, Gary. 1970. ``On Excess over the Boundary.'' \emph{The Annals of
  Mathematical Statistics} 41 (2): 520--527.
  https://doi.org/{10.1214/aoms/1177697092}.

\bibitem[Osborn et~al.(2024)]{osbornWastewaterSurveillanceSARSCoV22024}
Osborn, Mark~J., Shannon Champeau, Carolyn Meyer, Mason Hayden, Laura Landini,
  Stacey Stark, Stephanie Preekett, et~al. 2024. ``Wastewater {{Surveillance}}
  of {{SARS-CoV-2}} in {{Minnesota}}.'' \emph{Water} 16 (4): 541.
  https://doi.org/{10.3390/w16040541}.

\bibitem[Ouyang et~al.(2025)]{ouyangDynamicLinearModels2025}
Ouyang, Difan, Lappui Chung, Mark Osborn, Timothy~W. Schacker, and Charles~R.
  Doss. 2025. ``Dynamic {{Linear Models}} for {{Wastewater-Based Epidemiology}}
  with {{Missing Values}}: An {{Application}} to {{Covid-19 Surveillance}}.''
  \emph{Data Science in Science} 4 (1): 2562199.
  https://doi.org/{10.1080/26941899.2025.2562199}.

\bibitem[Pollak(1985)]{pollakOptimalDetectionChange1985}
Pollak, Moshe. 1985. ``Optimal {{Detection}} of a {{Change}} in
  {{Distribution}}.'' \emph{The Annals of Statistics} 13 (1): 206--227.

\bibitem[Roberts(1966)]{robertsComparisonControlChart1966}
Roberts, S.~W. 1966. ``A {{Comparison}} of {{Some Control Chart Procedures}}.''
  \emph{Technometrics} 8 (3): 411--430.
  https://doi.org/{10.1080/00401706.1966.10490374}.

\bibitem[Shiryaev(1963)]{shiryaevOptimumMethodsQuickest1963}
Shiryaev, A.~N. 1963. ``On {{Optimum Methods}} in {{Quickest Detection
  Problems}}.'' \emph{Theory of Probability \& Its Applications} 8 (1): 22--46.
  https://doi.org/{10.1137/1108002}.

\bibitem[Tartakovsky, Nikiforov, and
  Basseville(2019)]{Tartakovsky_Nikiforov_Basseville_2019}
Tartakovsky, Alexander, Igor Nikiforov, and Michele Basseville. 2019.
  ``Sequential Analysis, Hypothesis Testing and Changepoint Detection.''
  https://doi.org/{10.1201/b17279}.

\bibitem[Xian, Wang, and Liu(2018)]{xian2018nonparametric}
Xian, Xiaochen, Andi Wang, and Kaibo Liu. 2018. ``A nonparametric adaptive
  sampling strategy for online monitoring of big data streams.''
  \emph{Technometrics} 60 (1): 14--25.

\bibitem[Xu, Mei, and Moustakides(2015)]{10.1109/tit.2021.3074961}
Xu, Qunzhi, Yajun Mei, and George~V. Moustakides. 2015. ``Optimum Multi-Stream
  Sequential Change-Point Detection with Sampling Control.'' \emph{IEEE
  Transactions on Information Theory} 67 (11): 7627--7636.
  https://doi.org/{10.1109/tit.2021.3074961}.

\bibitem[Zhang and Mei(2023)]{zhang2022bandit}
Zhang, Wanrong, and Yajun Mei. 2023. ``Bandit change-point detection for
  real-time monitoring high-dimensional data under sampling control.''
  \emph{Technometrics} 65 (1): 33--43.

\end{thebibliography}
